\documentclass[10pt]{amsart}
\usepackage{amsmath,amssymb,amsthm}
\usepackage{graphicx}
\usepackage{hyperref}
\usepackage[initials,alphabetic]{amsrefs}

\mathchardef\ordinarycolon\mathcode`\:
\mathcode`\:=\string"8000
\begingroup \catcode`\:=\active
  \gdef:{\mathrel{\mathop\ordinarycolon}}
\endgroup

\makeatletter
\def\@captionfont{\footnotesize}
\makeatother

\numberwithin{equation}{section}

\newtheorem{theorem}{Theorem}[section]
\newtheorem{proposition}[theorem]{Proposition}
\newtheorem{lemma}[theorem]{Lemma}
\newtheorem{corollary}[theorem]{Corollary}
\newtheorem{mainthm}{Theorem}

\theoremstyle{remark}
\newtheorem{remark}[theorem]{Remark}

\newcommand{\R}{\mathbb{R}}
\newcommand{\N}{\mathbb{N}}
\newcommand{\T}{\mathcal{T}}

\title[Homogeneous solutions of $\Delta_p u=1$ in the plane for $p>2$]{Homogeneous solutions of $\boldsymbol{\Delta_p u=1}$\\ in the plane for $\boldsymbol{p>2}$}
\author{Arshak Petrosyan}
\address{Department of Mathematics, Purdue University, West Lafayette, IN 47907, USA}
\email{arshak@purdue.edu}
\date{}


\begin{document}

\begin{abstract}
We classify the homogeneous solutions of $\Delta_pu=1$ in the plane for $p>2$. Such solutions are necessarily homogeneous of degree $q=p/(p-1)$. Let $k\ge2$ be the integer with $k^2/2<p\le(k+1)^2/2$. We show that, up to rotation, there are exactly $k-1$ positive homogeneous solutions: the radial one and, for each $m=3,\dots,k$, a non-radial one of minimal angular period $2\pi/m$. The only other homogeneous solution is the one-dimensional solution $\frac1q|x\cdot e|^q$; in particular, there are no sign-changing ones. This is in sharp contrast with $p=2$, where the homogeneous solutions form a continuum. The proof reduces the problem to the period function of the conservative oscillator $\ddot y+y=y^{1-2p}$, whose monotonicity we establish via Chicone's criterion. As an application, we classify the homogeneous global solutions of the obstacle problem for the $p$-Laplacian in the plane: apart from the solutions above, the only one is the half-plane solution $\frac1q(x\cdot e)_+^q$.
\end{abstract}

\maketitle

\section{Introduction}\label{sec:intro}

For $1<p<\infty$ let $\Delta_pu=\operatorname{div}\big(|\nabla u|^{p-2}\nabla u\big)$ and $q=\frac p{p-1}$. This note is concerned with \emph{homogeneous} solutions of
\[
\Delta_pu=1\qquad\text{in }\R^n,
\]
i.e.\ weak solutions $u\in W^{1,p}_{\rm loc}(\R^n)$ with $u(\lambda x)=\lambda^\alpha u(x)$ for all $\lambda>0$. The degree is fixed by scaling: $v(x)=u(\lambda x)$ satisfies $\Delta_pv=\lambda^p$, while $v=\lambda^\alpha u$ gives $\Delta_pv=\lambda^{\alpha(p-1)}$, so $\alpha=q$. Two solutions are explicit: the one-dimensional solution $\frac1q|x\cdot e|^q$, $|e|=1$, and the radial solution $\frac1q\,c_0^{\,q}|x|^q$, where $c_0=n^{-1/p}$.

\medskip
\noindent\textbf{Problem.} \emph{Classify the homogeneous solutions of $\Delta_pu=1$ in $\R^n$.}
\medskip

For $p=2$ the answer is classical. Then $u-\frac{|x|^2}{2n}$ is harmonic and homogeneous of degree $2$, hence a quadratic polynomial, and the homogeneous solutions are exactly $\frac12\,x\cdot Ax$ with $A$ symmetric and $\operatorname{tr}A=1$. In the plane they form, up to rotation, the one-parameter family $\frac12\big(\lambda x_1^2+(1-\lambda)x_2^2\big)$, $\lambda\ge\frac12$. It contains positive solutions for $\frac12\le\lambda<1$, whose level sets realize every centred ellipse; the one-dimensional solution $\frac12x_1^2$ for $\lambda=1$; and sign-changing solutions for $\lambda>1$.

For $p\ne2$ the equation is nonlinear and degenerate, and no such structure is available. Homogeneous $p$-harmonic functions in the plane were found explicitly by Krol' \cite{Kr} and Aronsson \cite{Ar}; see \cites{KV,PV} for singular and separable $p$-harmonic functions in higher dimensions. For $\Delta_pu=1$ the right-hand side breaks the invariance $u\mapsto\lambda u$ of $\Delta_pu=0$: it fixes the degree, but the resulting profile equation is genuinely different. We give a complete answer for $n=2$ and $p>2$, and it is quite different (Theorems~\ref{prop:04} and \ref{thm:sign} below). There are only finitely many positive solutions, and for $2<p\le\frac92$ the radial one is the only one. There are no sign-changing solutions at all.

\subsection*{Motivation}
Homogeneous solutions of degree $q$ are natural candidates for blow-up limits. For instance, solutions of $\Delta_pu=f$ with $f\in L^\infty$ are of class $C^{1,\alpha}$ for some $\alpha>0$ \cites{DiB,To} (see \cites{Ur,Le} for $\Delta_pu=0$), and for $p>2$ they are expected to be of class $C^{1,\frac1{p-1}}=C^{q}$, the optimal regularity, as the one-dimensional solution shows. This is the $C^{p'}$ conjecture, proved in the plane in \cite{ATU}. Rescalings $\big(u(x_0+rx)-u(x_0)\big)/r^q$ at critical points $x_0$ are then bounded, and if $f$ is continuous with $f(x_0)=1$, their subsequential limits as $r\to0$ solve $\Delta_pu=1$ in $\R^n$. Whether these limits are homogeneous is not known, but homogeneous solutions are the simplest candidates.

A second motivation, and the one that led to this note, is the obstacle problem for the $p$-Laplacian,
\[
\Delta_pu=\chi_{\{u>0\}},\qquad u\ge0 .
\]
Solutions grow away from the free boundary $\partial\{u>0\}$ exactly at the rate $\operatorname{dist}(x,\partial\{u>0\})^{q}$ \cite{KKPS}; see also \cite{ALS}. Hence the rescalings $u(x_0+rx)/r^{q}$ at a free boundary point $x_0$ converge, along subsequences $r=r_j\to0$, to \emph{global solutions}: functions $u\in W^{1,p}_{\rm loc}(\R^n)$ with $u\ge0$ and
\begin{equation}\label{eq:obst}
\int_{\R^n}\big(|\nabla u|^{p-2}\nabla u\cdot\nabla\eta+\chi_{\{u>0\}}\eta\big)\,dx=0\qquad\text{for all }\eta\in C_c^\infty(\R^n).
\end{equation}
For $p=2$, Weiss' monotonicity formula \cite{W} shows that blow-ups are homogeneous of degree $2$. The homogeneous global solutions are then the half-space solutions $\frac12(x\cdot e)_+^2$, at regular points, and the nonnegative polynomial solutions $\frac12\,x\cdot Ax$, $A\ge0$, at singular points. This dichotomy is the starting point of the regularity theory of the free boundary \cites{Ca77,Ca98,PSU,FS}. For $p\ne2$ much less is known about the free boundary \cites{LS,FKR}. In particular, no monotonicity formula of Weiss type is known, and the homogeneity of blow-ups is open. Classifying the homogeneous global solutions is nevertheless a natural first step. On $\{u>0\}$ a global solution satisfies $\Delta_pu=1$, and if $\{u=0\}=\{0\}$ it is a positive homogeneous solution of $\Delta_pu=1$ in all of $\R^n$, the analogue of a polynomial solution. We carry out this classification in the plane in Theorem~\ref{thm:obst}.

\subsection*{Main results}
Throughout the rest of the paper, $p>2$. As a convention, we call a homogeneous function \emph{positive} if it is positive on $\R^n\setminus\{0\}$.

\begin{mainthm}[Classification of positive homogeneous solutions]\label{prop:04}
Let $k\ge2$ be the integer with $k^2/2<p\le (k+1)^2/2$. Up to rotation, there are exactly $k-1$ positive homogeneous solutions of $\Delta_p u=1$ in $\R^2$:
\begin{itemize}
\item the radial solution $u(x)=\frac1q\,c_0^{\,q}|x|^q$, where $c_0=2^{-1/p}$;
\item for $p>9/2$ and each $m=3,\dots,k$, one non-radial solution of minimal angular period $2\pi/m$.
\end{itemize}
In particular, for $2<p\le 9/2$ the only positive homogeneous solution is the radial one. For each of the $k-1$ solutions, $u^{1/q}$ is convex.
\end{mainthm}

\begin{figure}
  \begin{tabular}{@{}c@{\quad}c@{}}
    \includegraphics[scale=0.5]{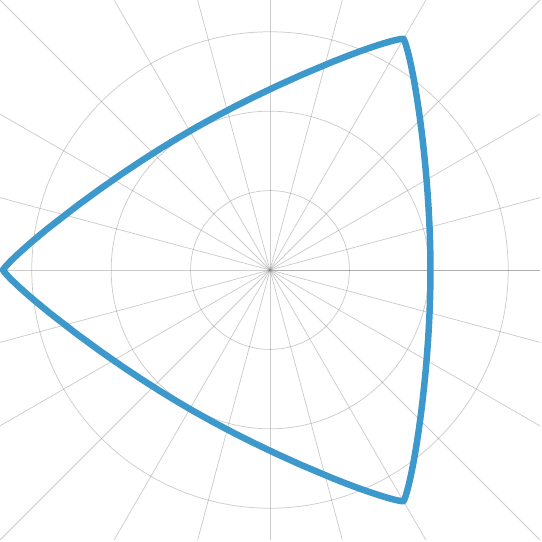} & \includegraphics[scale=0.5]{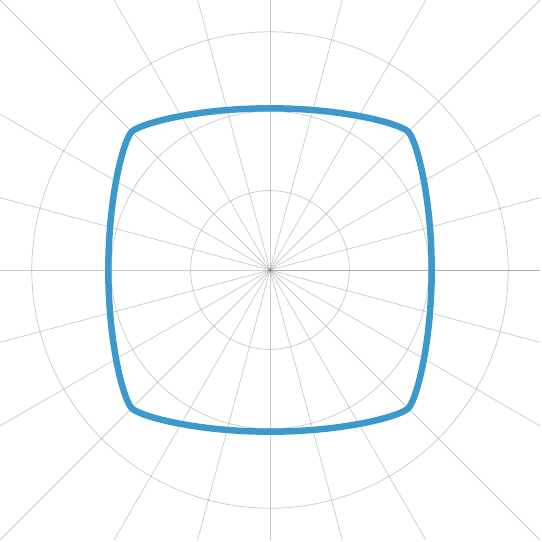}\\
    {\footnotesize $m=3$} & {\footnotesize $m=4$}\\[6pt]
    \includegraphics[scale=0.5]{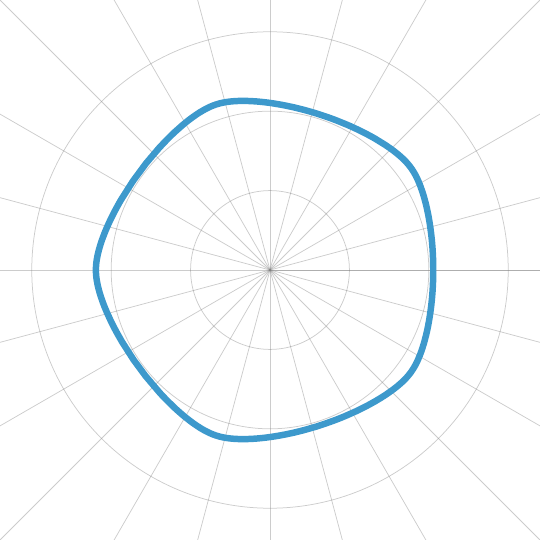} & \includegraphics[scale=0.5]{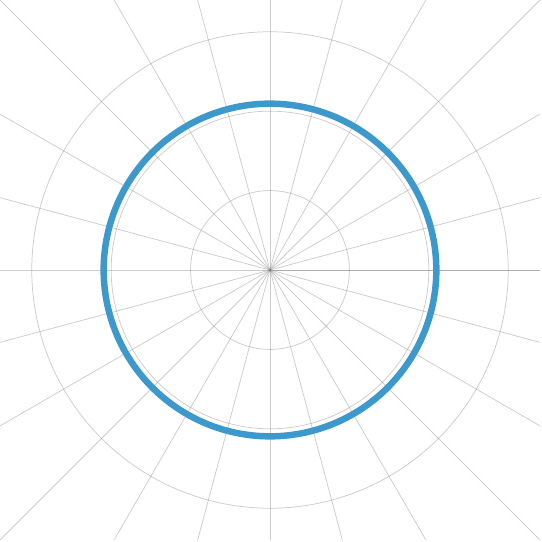}\\
    {\footnotesize $m=5$} & {\footnotesize radial}
  \end{tabular}
  \caption{Level sets $\{u=\frac1q\}$ for positive homogeneous solutions of
    ${\Delta_pu=1}$ for $p=15\in(5^2/2,6^2/2]$. By
    Theorem~\ref{prop:04}, there are four solutions, up to rotation:
    the radial one and three non-radial ones with minimal
    angular periods $2\pi/m$, $m=3,4,5$.}
  \label{fig:sol-p15}
\end{figure}

(See Fig.~\ref{fig:sol-p15} for an illustration.)

\begin{mainthm}[Nonexistence of sign-changing homogeneous solutions]\label{thm:sign}
Let $u\in W^{1,p}_{\rm loc}(\R^2)$ be a homogeneous weak solution of $\Delta_pu=1$ in $\R^2$. Then $u$ is one of the following:
\begin{itemize}
\item a positive homogeneous solution (classified up to rotation in Theorem~\ref{prop:04});
\item the one-dimensional solution $u(x)=\frac1q\,|x\cdot e|^q$ for some unit vector $e$.
\end{itemize}
In particular, there are no sign-changing homogeneous solutions.
\end{mainthm}

For the obstacle problem, the scaling argument above, applied with right-hand side $\chi_{\{u>0\}}$, shows that every homogeneous global solution $u\not\equiv0$ has degree $q$. Indeed, $\{u>0\}$ is a cone, so $\chi_{\{u>0\}}$ is invariant under dilations, and it is not a.e.\ zero since $u\ge0$ and $u\not\equiv0$.

\begin{mainthm}[Homogeneous global solutions of the $p$-obstacle problem]\label{thm:obst}
Let $p>2$, and let $u\not\equiv0$ be a homogeneous global solution of the $p$-obstacle problem in $\R^2$. Then, after a rotation, $u$ is one of the following:
\begin{enumerate}
\item[(a)] the \emph{half-plane solution} $u(x)=\frac1q\,(x_1)_+^{q}$;
\item[(b)] the \emph{one-dimensional solution} $u(x)=\frac1q\,|x_1|^{q}$;
\item[(c)] one of the positive solutions of Theorem~\ref{prop:04}.
\end{enumerate}
Conversely, each of these is a homogeneous global solution. In particular, up to rotation there are only finitely many homogeneous global solutions, and the coincidence set $\{u=0\}$ is a half-plane, a line, or the origin.
\end{mainthm}

Compared with Theorems~\ref{prop:04} and \ref{thm:sign}, the only new solution is the half-plane solution (a). It arises because the profile of $u$ on each component of $\{u>0\}$ must be the one-dimensional one. Compared with $p=2$, the half-space solution persists, while the continuum of polynomial solutions collapses to the finite list (b), (c).

Together, Theorems~\ref{prop:04} and \ref{thm:sign} give the complete list of homogeneous solutions of $\Delta_pu=1$ in the plane for every $p>2$.

The convexity of $u^{1/q}=u^{(p-1)/p}$ in Theorem~\ref{prop:04} (see Proposition~\ref{prop:convex}) parallels a result of Sakaguchi \cite{Sa}: if $\Omega$ is a bounded convex domain and $v$ solves $-\Delta_pv=1$ in $\Omega$ with $v=0$ on $\partial\Omega$, then $v^{(p-1)/p}$ is concave. For $p=2$ the positive homogeneous solutions are $\frac12\,x\cdot Ax$ with $A$ positive definite and $\operatorname{tr}A=1$, and $u^{1/2}$ is a Euclidean norm.

\subsection*{The key ingredient}
All three theorems rest on a single statement about an ODE. Writing a positive homogeneous solution as $u=\frac1q\,r^qf(t)^q$ turns $\Delta_pu=1$ into a second-order ODE for the profile $f$, and $u$ is a solution in the plane if and only if $f$ is $2\pi$-periodic (Sec.~\ref{sec:phase}). For $p=2$ all nonconstant positive solutions of this ODE have minimal period $\pi$, which is why the homogeneous solutions form a continuum. For $p>2$ we show that the minimal period increases strictly, from $2\pi/\sqrt{2p}$ to $\pi$, along the one-parameter family of nonconstant positive solutions (Theorem~\ref{prop:03}). This is the main technical result of the paper. A non-radial solution needs a profile of minimal period $2\pi/m$ in this range for some integer $m$, i.e.\ $3\le m<\sqrt{2p}$, which is the origin of the condition $k^2/2<p\le(k+1)^2/2$ in Theorem~\ref{prop:04}. Theorem~\ref{thm:sign} uses the same period function: sign-changing profiles would have period $2\pi$ minus a period from this family. Theorem~\ref{thm:obst} then follows from Theorem~\ref{prop:04} and the phase-plane analysis of Sec.~\ref{sec:sign}.

\subsection*{Overview of the paper}
In Sec.~\ref{sec:phase} we write a positive homogeneous solution in polar coordinates as $u=\frac1q\,r^qf(t)^q$, write down the second-order ODE for the profile $f$, and state Theorem~\ref{prop:03}. Its proof occupies Secs.~\ref{sec:phase}--\ref{sec:proofA} and has two main steps.
\begin{itemize}
\item \emph{A hidden oscillator} (Secs.~\ref{sec:phase}--\ref{sec:osc}). We take the polar angle $\theta$ of $\nabla u$, instead of the polar angle $t$ of $x$, as the independent variable, and a suitable function $y$ of $|\nabla u|$ on the level curve $\{u=\frac1q\}$ as the unknown. In these variables the profile equation becomes the conservative oscillator
\[
\ddot y+y=y^{1-2p},
\]
and the minimal period of $f$ equals the period $T(E)$ of the oscillator at the corresponding energy $E$. For $p=2$ this is the Ermakov--Pinney equation \cites{Er,Pi}, all of whose nonconstant solutions have period $\pi$; this explains the continuum of solutions in that case.
\item \emph{Chicone's criterion} (Secs.~\ref{sec:chicone}--\ref{sec:proofA}). A change of variables turns $T(E)$ into the period function of the potential $W(x)=x^2-q\,x^{2/q}$. We verify for $W$ the convexity condition in Chicone's criterion \cite{C} (see also \cites{Sc,CS}), which implies that the period increases strictly with the energy. The limiting values $2\pi/\sqrt{2p}$ and $\pi$ are computed directly.
\end{itemize}
The remaining sections prove the main theorems.
\begin{itemize}
\item \emph{Positive solutions} (Sec.~\ref{sec:proofB}). Theorem~\ref{prop:04} follows from Theorem~\ref{prop:03} by counting the profiles whose minimal period is $2\pi/m$, as explained above.
\item \emph{Sign-changing solutions} (Sec.~\ref{sec:sign}). For a homogeneous solution $u=r^qg(t)$ of arbitrary sign we extend the variables above to the whole phase plane of $(g,g')$ minus the origin. A profile that changes sign follows an orbit of the same oscillator, but in the opposite direction, and its minimal period is $2\pi-T(E)\in(\pi,2\pi)$, so it is never $2\pi$-periodic. The key point is that the only profiles reaching $g=g'=0$ are those of the one-dimensional solutions $\frac1q|x\cdot e|^q$.
\item \emph{The obstacle problem} (Sec.~\ref{sec:obst}). If the coincidence set $\{u=0\}$ is the origin, Theorem~\ref{prop:04} applies. Otherwise the profile $g\ge0$ satisfies $g=g'=0$ at the endpoints of each component of $\{g>0\}$, so by the previous step $g=\frac1q\cos^q(t-t_0)$ there. Hence each component of $\{u>0\}$ is a half-plane, which gives the solutions (a) and (b).
\end{itemize}

\section{The profile equation and the period function}\label{sec:phase}

In this section we reduce $\Delta_pu=1$ for positive homogeneous $u$ to an ODE for the profile and state the main technical result of the paper, the monotonicity of the period function (Theorem~\ref{prop:03}). Theorems~\ref{prop:04}, \ref{thm:sign}, and \ref{thm:obst} all rest on it, and its proof occupies the rest of this section and Secs.~\ref{sec:osc}--\ref{sec:proofA}. We then derive the key identity \eqref{eq:key}. Next we introduce the phase variables $\varphi$, $\zeta$, and $\sigma$, in which the equation becomes the first-order system \eqref{eq:phase}, and show that only $c\in(c_0,1)$ can produce positive periodic solutions (Lemma~\ref{lem:admissible}). As a by-product, we show that $u^{1/q}$ is convex for every positive homogeneous solution $u$ (Proposition~\ref{prop:convex}). Finally, we take the polar angle $\theta$ of $\nabla u$ as the new independent variable and show that this change of variable preserves periods (Lemma~\ref{lem:period}).

\subsection*{Reduction to an ODE on the circle}
Writing a positive homogeneous function as $u(re^{it})=\frac1q\,r^{q}f(t)^{q}$, with $f>0$ smooth and $2\pi$-periodic, and $e_r=e^{it}$, $e_t=ie^{it}$, we have
\begin{align*}
\nabla u&=r^{q-1}f^{q-1}\big(f\,e_r+f'\,e_t\big),\\
|\nabla u|&=r^{q-1}f^{q-1}R,\qquad R^2:=f^2+f'^2.
\end{align*}
Then $|\nabla u|^{p-2}\nabla u=r\,fR^{p-2}\big(f\,e_r+f'\,e_t\big)$, and since $\operatorname{div}(a\,e_r+b\,e_t)=r^{-1}\partial_r(ra)+r^{-1}\partial_t b$, we obtain
\begin{align*}
\Delta_pu&=r^{-1}\partial_r\big(r^2f^2R^{p-2}\big)+\big(fR^{p-2}f'\big)'\\
&=\big(fR^{p-2}f'\big)'+2f^2R^{p-2},
\end{align*}
so the equation $\Delta_p u=1$ becomes (see Lemma~\ref{lem:profile} for profiles of arbitrary sign)
\begin{equation}\label{eq:02}
\big(fR^{p-2}f'\big)'+2f^2R^{p-2}=1.
\end{equation}
After a rotation, we may impose
\begin{equation}\label{eq:03}
f(0)=c=\max f,\qquad f'(0)=0 .
\end{equation}
Every positive homogeneous solution arises in this way. Indeed, let $u>0$ on $\R^2\setminus\{0\}$ be a homogeneous weak solution of $\Delta_pu=1$. By scaling (see the Introduction), $u$ has degree $q$. Weak solutions are of class $C^{1,\alpha}_{\rm loc}$, and Euler's identity $x\cdot\nabla u=qu>0$ shows that $\nabla u\neq0$ on $\R^2\setminus\{0\}$, where the equation is therefore uniformly elliptic with smooth structure; by standard bootstrap, $u\in C^\infty(\R^2\setminus\{0\})$. Hence $f=\big(q\,u(\cos t,\sin t)\big)^{1/q}$ is a smooth, positive, $2\pi$-periodic solution of \eqref{eq:02}.

Conversely, a positive solution of \eqref{eq:02}--\eqref{eq:03} defines a solution of $\Delta_pu=1$ in the plane if and only if it is $2\pi$-periodic, i.e.\ if and only if it is constant or its minimal period divides $2\pi$ (see Sec.~\ref{sec:proofB} for the behavior at the origin). The constant solution $f\equiv c_0=2^{-1/p}$ gives the radial solution in Theorem~\ref{prop:04}, while $f=\cos t$ on $(-\frac\pi2,\frac\pi2)$, extended by $0$, gives the half-plane solution $\frac1q(x_1)_+^q$ of the obstacle problem, and $|\cos t|$ gives the one-dimensional solution $\frac1q|x_1|^q$. For $p=2$ all nonconstant positive solutions have the same period $\pi$, which is why there is a continuum of solutions. For $p>2$ the period depends on $c$, and the whole classification rests on understanding this dependence.

\begin{theorem}[Monotonicity of the period function]\label{prop:03}
For $c_0<c<1$ the solution of \eqref{eq:02}--\eqref{eq:03} is positive and periodic, its minimal period $\tau(c)$ is a strictly increasing $C^1$ function of $c$, and
\[
\tau(c_0^+)=\frac{2\pi}{\sqrt{2p}}<\tau(c)<\tau(1^-)=\pi .
\]
\end{theorem}

Theorem~\ref{prop:03} is the analytic core of the paper: the classification in Theorems~\ref{prop:04}--\ref{thm:obst} is derived from it in Secs.~\ref{sec:proofB}--\ref{sec:obst}.

\subsection*{A key identity}
Expanding the derivative in \eqref{eq:02}, using $(R^2)'=2f'(f+f'')$, and multiplying by $R^{4-p}$, we obtain the key identity
\begin{equation}\label{eq:key}
f\,(f+f'')\,\big(f^2+(p-1)f'^2\big)=(1-R^p)\,R^{4-p}.
\end{equation}
For $f>0$ the coefficient of $f''$ in \eqref{eq:02}, namely $R^{p-4}f\,(f^2+(p-1)f'^2)$, is positive, so the initial value problem \eqref{eq:02}, $f(0)=c>0$, $f'(0)=0$, is uniquely solvable as long as $f>0$, and the solution is even in $t$ since \eqref{eq:02} is invariant under $t\mapsto -t$.

\subsection*{Phase variables}

\begin{figure}
\begin{picture}(261,175)
  \put(0,0){\includegraphics[scale=1]{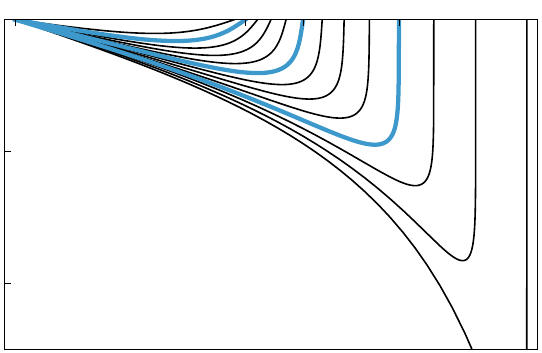}}
  \put(5,165){\footnotesize $0$}
  \put(110.3,165){\footnotesize $\pi/5$}
  \put(138.4,165){\footnotesize $\pi/4$}
  \put(185.5,165){\footnotesize $\pi/3$}
  \put(-5,157){\footnotesize $0$}
  \put(-11,31){\footnotesize $-2$}
  \put(-11,94){\footnotesize $-1$}
\end{picture}
\caption{The graphs of $\zeta=f'/f$ for $p=15$ on half a period,
  ${0<t<\tau(c)/2}$, for varying values of $c$ between
  $c_0=2^{-1/15}$ and $1$. The highlighted curves, ending at $t=\pi/m$,
  $m=3,4,5$, correspond to the solutions in Fig.~\ref{fig:sol-p15}.
  Periods range from ${\tau(c_0^+)=2\pi/\sqrt{30}}$ to
  ${\tau(1^-)=\pi}$ by Theorem~\ref{prop:03}.}
\label{fig:zeta15}
\end{figure}

For $f>0$ set
\[
\varphi=\arctan\frac{f'}{f}\in\Big(-\frac\pi2,\frac\pi2\Big),\qquad
\zeta=\frac{f'}{f}=\tan\varphi,\qquad
\sigma=R^{-p}-1,
\]
\[
w=\frac{f^2+(p-1)f'^2}{R^2}=\frac{1+(p-1)\zeta^2}{1+\zeta^2}\in[1,p-1].
\]
Thus $(R,\varphi)$ are polar coordinates of the state: $f=R\cos\varphi$ and $f'=R\sin\varphi$. (The graphs of $\zeta$ for $p=15$ and several values of $c$ are shown in Fig.~\ref{fig:zeta15}.)

\emph{Interpretation.} By the formula for $\nabla u$ above, $\varphi$ is the angle from the radial direction $e_r$ to $\nabla u$, and on the level curve $\{u=\frac1q\}=\{rf=1\}$ one has $|\nabla u|=R$. We stress that $\varphi$ is defined pointwise, by the principal branch of $\arctan$, as a function of the current state $(f,f')$ on $\{f>0\}$. It is not a continuous lift of an angle, so it cannot accumulate multiples of $2\pi$: if the state returns to a previous value, so does $\varphi$. This is used in Lemma~\ref{lem:period}.
Since $1-R^p=\sigma R^p$, identity \eqref{eq:key} reads $f(f+f'')=\sigma R^2/w$. Therefore
\begin{align*}
\sigma'&=-\frac p2R^{-p-2}(R^2)'=-pR^{-p-2}\,\zeta\, f(f+f'')=-p\,\frac{\sigma(1+\sigma)\zeta}{w},\\
\zeta'&=\frac{ff''-f'^2}{f^2}=\frac{f(f+f'')-R^2}{f^2}=(1+\zeta^2)\Big(\frac{\sigma}{w}-1\Big),
\end{align*}
that is,
\begin{equation}\label{eq:phase}
\sigma'=-p\,\frac{\sigma(1+\sigma)\zeta}{w},\qquad \zeta'=(1+\zeta^2)\Big(\frac{\sigma}{w}-1\Big).
\end{equation}
In particular, since $\sigma'$ equals $\sigma$ times a continuous function of $t$, we have $\sigma(t)=\sigma(0)\exp\big(-p\int_0^t\frac{(1+\sigma)\zeta}{w}\big)$. Hence the sign of $\sigma$, i.e.\ of $1-R$, is preserved along solutions (as long as $f>0$).

\begin{lemma}\label{lem:admissible}
Let $f$ solve \eqref{eq:02} with $f(0)=c=\max f>0$, $f'(0)=0$.
\begin{enumerate}
\item[(a)] $f''(0)=(1-2c^p)/c^{p-1}$; hence $c\ge c_0$, and $c=c_0$ gives exactly $f\equiv c_0$.
\item[(b)] If $c=1$, then $f(t)=\cos t$ on the positivity interval $(-\pi/2,\pi/2)$, so $f$ vanishes at $t=\pm\pi/2$.
\item[(c)] If $c>1$, then $f$ is not a positive periodic function.
\end{enumerate}
\end{lemma}

\begin{proof}
(a) Evaluate \eqref{eq:key} at $t=0$: $c\cdot(c+f''(0))\cdot c^2=(1-c^p)c^{4-p}$. If $c<c_0$ then $f''(0)>0$, contradicting maximality; if $c=c_0$ the constant $c_0$ solves the problem, and we conclude by uniqueness.
(b) If $c=1$ then $\sigma(0)=0$, hence $\sigma\equiv0$, $R\equiv1$, and \eqref{eq:key} gives $f''=-f$ as long as $f>0$.
(c) If $c>1$ then $\sigma<0$, i.e.\ $R>1$, for all $t$, and \eqref{eq:key} gives $f''<-f<0$. A $C^2$ periodic function cannot be strictly concave.
\end{proof}

Hence Theorem~\ref{prop:03} concerns exactly $c\in(c_0,1)$, for which $\sigma>0$.

\begin{proposition}[Power convexity]\label{prop:convex}
Let $u$ be a positive homogeneous solution of $\Delta_pu=1$ in $\R^2$. Then $u^{1/q}$ is convex. More precisely, the level curves of $u$ have positive curvature, and $u^{1/q}$ is the gauge function of the strictly convex set $\{u<1\}$.
\end{proposition}

\begin{proof}
Write $u=\frac1q\,r^qf(t)^q$. As shown at the beginning of this section, $f$ is a smooth, positive, $2\pi$-periodic solution of \eqref{eq:02}. Since rotations preserve convexity, we may rotate so that $f(0)=\max f$ and $f'(0)=0$. Then Lemma~\ref{lem:admissible} gives $c=\max f\in[c_0,1)$, hence $\sigma>0$ everywhere. (For $c=c_0$, $\sigma\equiv1$.)

The sublevel set $\{u<\frac1q\}=\{re^{it}:\ r<1/f(t)\}$ is the region enclosed by the closed polar graph $\Gamma:\ r=\rho(t):=1/f(t)$, $t\in[0,2\pi]$, which is a simple closed curve around the origin. The curvature of a polar curve $r=\rho(t)$, traversed counterclockwise, is
\[
\kappa=\frac{\rho^2+2\rho'^2-\rho\rho''}{(\rho^2+\rho'^2)^{3/2}} .
\]
For $\rho=1/f$ we have $\rho^2+2\rho'^2-\rho\rho''=(f+f'')/f^3$ and $\rho^2+\rho'^2=R^2/f^4$, so $\kappa=f^3(f+f'')/R^3$. By \eqref{eq:key}, in the form $f(f+f'')=\sigma R^2/w$,
\[
\kappa=\frac{f^2\,\sigma}{w\,R}>0 .
\]
A simple closed $C^2$ curve with positive curvature bounds a strictly convex domain. Hence $\{u<\frac1q\}$ is strictly convex, and by homogeneity so is every sublevel set $\{u<s\}=(qs)^{1/q}\{u<\frac1q\}$.

Finally, $u^{1/q}=q^{-1/q}\,r\,f(t)$ is positive off the origin, homogeneous of degree one, and its unit sublevel set $\{u<1\}=q^{1/q}\{u<\frac1q\}$ is convex. It is therefore the gauge function of this convex set, and hence a convex function.
\end{proof}

\begin{remark}
The convexity of $\{u<\frac1q\}$ is also reflected in the fact, shown below, that the angle $\theta$ of $\nabla u$, i.e.\ the normal direction of $\Gamma$, is strictly increasing in $t$. Moreover, since $\operatorname{sgn}\kappa=\operatorname{sgn}\sigma=\operatorname{sgn}(1-R)$, Lemma~\ref{lem:admissible}(c) also has a geometric reading: if $c>1$, then $\kappa<0$ everywhere, which is impossible for a simple closed curve traversed counterclockwise, whose total curvature is $2\pi$.
\end{remark}

\subsection*{The gradient angle as new time}
Let $\theta:=t+\varphi(t)$. By \eqref{eq:phase}, $\varphi'=\zeta'/(1+\zeta^2)=\sigma/w-1$, so
\[
\frac{d\theta}{dt}=\frac{\sigma}{w}>0 \qquad (c<1).
\]
Since $\nabla u$ is parallel to $f\,e_r+f'\,e_t$, $\theta$ is the polar angle of $\nabla u$; moreover $1/R$ is the support function of the level curve $\{u=\frac1q\}$ in the direction $\theta$, so $d\theta/dt>0$ expresses the strict convexity of the level curves. Denoting $d/d\theta$ by a dot, \eqref{eq:phase} becomes
\begin{equation}\label{eq:phasetheta}
\dot\sigma=-p(1+\sigma)\zeta,\qquad
\dot\zeta=1+\zeta^2-\frac{1+(p-1)\zeta^2}{\sigma}.
\end{equation}
The change of independent variable from $t$ to $\theta$ does not change periods.

\begin{lemma}\label{lem:period}
Let $f$ be a positive solution of \eqref{eq:02} on $\R$ such that $\theta=t+\varphi(t)$ is an increasing bijection of $\R$ onto itself, and regard the state $(f,f')$ also as a function of $\theta$. Then, for every $s>0$, $f$ is $s$-periodic in $t$ if and only if $(f,f')$ is $s$-periodic in $\theta$. In particular, if $f$ is nonconstant, its minimal period in $t$ equals the minimal period of $(f,f')$ in $\theta$.
\end{lemma}

\begin{proof}
Note that $f$ is $s$-periodic in $t$ if and only if $(f,f')$ is. The key point is that $\varphi=\arctan(f'/f)$ is a function of the current state $(f,f')$, so $\varphi(t_1)=\varphi(t_2)$ whenever $(f,f')(t_1)=(f,f')(t_2)$.

Suppose $(f,f')(t+s)=(f,f')(t)$ for all $t$. Then $\varphi(t+s)=\varphi(t)$, so $\theta(t+s)=\theta(t)+s$. Hence the state at $\theta(t)+s$ is the state at time $t+s$, which equals the state at $\theta(t)$; as $\theta(t)$ ranges over $\R$, the state is $s$-periodic in $\theta$.

Conversely, suppose the state is $s$-periodic in $\theta$. Given $t$, let $t'$ be the time with $\theta(t')=\theta(t)+s$. Then $(f,f')(t')=(f,f')(t)$, hence $\varphi(t')=\varphi(t)$ and $t'=\theta(t')-\varphi(t')=\theta(t)+s-\varphi(t)=t+s$. Thus $(f,f')(t+s)=(f,f')(t)$ for all $t$.

So $f$ in $t$ and $(f,f')$ in $\theta$ have the same set of periods, and in particular the same minimal period if $f$ is nonconstant.
\end{proof}

\section{The hidden oscillator}\label{sec:osc}

Here we show that, with $\theta$ as time, $y=\sigma^{1/p}$ satisfies the conservative oscillator equation $\ddot y+y=y^{1-2p}$ (Proposition~\ref{prop:osc}). Consequently, for $c\in(c_0,1)$ the solution of \eqref{eq:02}, \eqref{eq:03} is global, positive, and periodic, and its minimal period $\tau(c)$ equals the period $T(E)$ of the corresponding closed orbit of the oscillator (Corollary~\ref{cor:osc}).

\begin{proposition}\label{prop:osc}
Let $c\in(c_0,1)$ and put $y:=\sigma^{1/p}$ and
\[
V(y)=\frac{y^2}{2}+\frac{y^{2-2p}}{2(p-1)}.
\]
Then $y$, as a function of $\theta$, satisfies
\[
\ddot y+y=y^{1-2p},
\]
with conserved energy $E=\tfrac12\dot y^2+V(y)$. In terms of $(\sigma,\zeta)$,
\begin{equation}\label{eq:energy}
E=\frac12\,\sigma^{-2/q}\Big[(1+\sigma)^2\zeta^2+\sigma^2+\frac{1}{p-1}\Big],
\end{equation}
which is therefore an explicit first integral of \eqref{eq:02}.
\end{proposition}

\begin{proof}
By \eqref{eq:phasetheta}, $\dot y=\frac1p\sigma^{1/p-1}\dot\sigma=-\sigma^{1/p-1}(1+\sigma)\zeta$. Differentiating once more, using $\dot\sigma=-p(1+\sigma)\zeta$ and $\sigma\dot\zeta=\sigma(1+\zeta^2)-1-(p-1)\zeta^2$, we get
\begin{align*}
\ddot y&=-\sigma^{\frac1p-2}(1+\sigma)\Big[(p-1)(1+\sigma)\zeta^2-p\sigma\zeta^2+\sigma(1+\zeta^2)-1-(p-1)\zeta^2\Big]\\
&=\sigma^{\frac1p-2}(1+\sigma)(1-\sigma),
\end{align*}
since the coefficient of $\zeta^2$ in the bracket vanishes. As $\sigma^{1/p-2}=y^{1-2p}$ and $\sigma^{1/p}=y$, this is $\ddot y=y^{1-2p}-y=-V'(y)$. Hence $E=\frac12\dot y^2+V(y)$ is constant, and inserting the expression for $\dot y$ and $y^{2-2p}=\sigma^{2/p-2}=\sigma^{-2/q}$ gives \eqref{eq:energy}.
\end{proof}

\begin{corollary}\label{cor:osc}
Let $c\in(c_0,1)$. Then the solution $f$ of \eqref{eq:02}, \eqref{eq:03} exists for all $t\in\R$, is positive and periodic, has exactly one maximum and one minimum per period, and its minimal period $\tau(c)$ equals the period $T(E)$ of the orbit of $\ddot y+y=y^{1-2p}$ with left turning point $y_-=(c^{-p}-1)^{1/p}\in(0,1)$ and energy $E=V(y_-)$:
\[
T(E)=2\int_{y_-}^{y_+}\frac{dy}{\sqrt{2(E-V(y))}},
\]
where $y_+>1$ is the right turning point, $V(y_+)=E$. Moreover $E$ increases strictly from $q/2$ to $+\infty$ as $c$ increases from $c_0$ to $1$.
\end{corollary}

\begin{proof}
\emph{Step 1: change of state variables.} Let $\Omega=\{(f,f'):f>0,\ R<1\}$. The map $\Psi(f,f')=(\sigma,\zeta)=(R^{-p}-1,\,f'/f)$ is a diffeomorphism of $\Omega$ onto $(0,\infty)\times\R$, with smooth inverse
\begin{gather*}
R=(1+\sigma)^{-1/p}\in(0,1),\qquad \varphi=\arctan\zeta\in(-\tfrac\pi2,\tfrac\pi2),\\
f=R\cos\varphi>0,\qquad f'=R\sin\varphi .
\end{gather*}
The map $\Phi(\sigma,\zeta)=(y,Y)=\big(\sigma^{1/p},\,-\sigma^{1/p-1}(1+\sigma)\zeta\big)$ is a diffeomorphism of $(0,\infty)\times\R$ onto itself, with inverse $\sigma=y^p$, $\zeta=-Y\sigma^{1-1/p}/(1+\sigma)$ (for fixed $\sigma$ it is linear in $\zeta$ with nonzero coefficient).

\emph{Step 2: orbits go to orbits.} On $\{f>0\}$, \eqref{eq:02} is equivalent to a smooth first-order system for $(f,f')$, and \eqref{eq:phase} is its push-forward by $\Psi$. The vector field \eqref{eq:phase} equals $\frac{\sigma}{w}$ times the field \eqref{eq:phasetheta}, and $\frac\sigma w>0$ on $(0,\infty)\times\R$. The computation in the proof of Proposition~\ref{prop:osc} used only \eqref{eq:phasetheta}, so it is an identity between vector fields: $\Phi$ pushes \eqref{eq:phasetheta} forward to the oscillator field $(y,Y)\mapsto(Y,\,y^{1-2p}-y)$. Hence, if $(f,f')(t)$ solves \eqref{eq:02} in $\Omega$ and $\theta'(t)=\sigma/w$, then $Z(t):=\Phi\Psi(f,f')(t)$ satisfies $Z(t)=\mathbf Y(\theta(t))$, where $\mathbf Y=(y,\dot y)$ is the solution of $\ddot y+y=y^{1-2p}$ with $\mathbf Y(\theta(0))=Z(0)$. Indeed, both sides solve the same time-changed system with the same initial value.

\begin{figure}
 \begin{picture}(195,195)
   \put(0,0){\includegraphics[scale=.75]{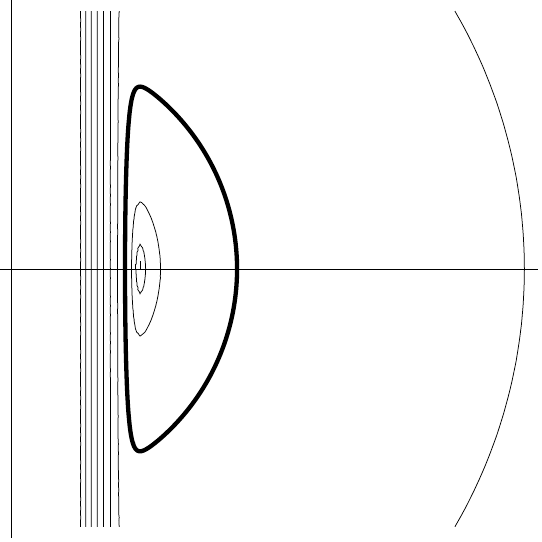}}
   \put(34,103){\footnotesize $y_-$}
   \put(88,103){\footnotesize $y_+$}
   \put(183,103){\footnotesize $y$}
   \put(-5,185){\footnotesize $Y$}
   \put(49,103){\footnotesize $1$}
   \put(75,44){\footnotesize $\Gamma_E$}
   \put(79,131.5){\scalebox{1.8}{\vector(1,-2){0}}}
 \end{picture}
 \caption{An orbit $\Gamma_E={\tfrac12Y^2+V(y)=E}$ of the oscillator $\ddot y+y=y^{1-2p}$ with $E>V(1)=q/2$, shown for $p=15$.}
 \label{fig:GammaE}
\end{figure}

\emph{Step 3: orbits of the oscillator.} The potential $V$ has the unique critical point ${y=1}$ (corresponding to $R=c_0$, $\zeta=0$), and $V(y)\to+\infty$ as ${y\to0^+}$ and as ${y\to+\infty}$. Hence every level set $\Gamma_E=\{\frac12Y^2+V(y)=E\}$ with $E>V(1)$ is a compact closed orbit surrounding $(1,0)$. (See Fig.~\ref{fig:GammaE}.) It has exactly two turning points ${y_-<1<y_+}$, the solutions of $V(y)=E$. Off the turning points ${Y=\pm\sqrt{2(E-V(y))}}\neq0$, so on each of the two arcs of $\Gamma_E$ the coordinate $y$ is strictly monotone in $\theta$ and $d\theta=dy/Y$. Thus each arc is traversed in time $\int_{y_-}^{y_+}dy/\sqrt{2(E-V(y))}$, which is finite since $V'(y_\pm)\neq0$, and the minimal period is $T(E)$; see, e.g., \cite{Arn}*{Sec.~4}.

\emph{Step 4: global existence and positivity.} Since $c<1$, the initial state $(c,0)$ lies in $\Omega$. As long as the solution of \eqref{eq:02} exists and stays in $\Omega$, Step~2 shows that $Z(t)\in\Gamma_E$ with $E=\frac12\dot y^2+V(y)$ evaluated at $Z(0)$. So $(f,f')(t)$ lies in $K:=(\Phi\Psi)^{-1}(\Gamma_E)$, which is a compact subset of $\Omega$, being the preimage of a compact set under a homeomorphism. A solution of a smooth autonomous system confined to a compact subset of its domain exists for all $t\in\R$. Hence $f$ exists globally, and $f\ge\min_K f>0$. Moreover $d\theta/dt=\sigma/w\ge\min_K\sigma/(p-1)>0$, so $\theta:\R\to\R$ is an increasing bijection, and the whole closed orbit $\Gamma_E$ is traversed. Note that the bound $R<1$ alone, i.e.\ Lemma~\ref{lem:admissible}, does not exclude $f$ reaching $0$: the borderline case $c=1$, $f=\cos t$, has $R\equiv1$ and does vanish.

\emph{Step 5: the period identity.} The initial state $(f,f')=(c,0)$ corresponds to $Z(0)=(y_-,0)$ with $y_-=\sigma(0)^{1/p}=(c^{-p}-1)^{1/p}$, so $E=V(y_-)$. By Step~2, $(f,f')(t)=(\Phi\Psi)^{-1}\big(\mathbf Y(\theta(t))\big)$ for all $t$, i.e.\ the state, as a function of $\theta$, is $(\Phi\Psi)^{-1}\circ\mathbf Y$. Since $\Phi\Psi$ is injective and $\mathbf Y$ has minimal period $T(E)$, the state, as a function of $\theta$, has minimal period $T(E)$. By Step~4, $\theta$ is an increasing bijection of $\R$, so Lemma~\ref{lem:period} gives $\tau(c)=T(E)$.

\emph{Step 6: remaining claims.} The zeros of $f'$ correspond to the two turning points, so $f$ has one maximum and one minimum per period; moreover $f=R\cos\varphi\le R\le R(0)=c$, since $R=(1+y^p)^{-1/p}$ is largest when $y=y_-$, so indeed $c=\max f$, consistent with \eqref{eq:03}. Finally $c\mapsto y_-$ is decreasing onto $(0,1)$ and $V$ is decreasing on $(0,1)$ with $V(1)=\frac12+\frac1{2(p-1)}=\frac q2$, so $E=V(y_-)$ increases from $q/2$ to $\infty$.
\end{proof}

\begin{remark}
For $p=2$ the oscillator is $\ddot y+y=y^{-3}$, all of whose orbits have period $\pi$; this is the isochronicity of the case $p=2$.
\end{remark}

\section{Reduction to a potential with convex Chicone function}\label{sec:chicone}

\begin{figure}
\begin{picture}(195,120)
  \put(0,0){\includegraphics[height=120pt]{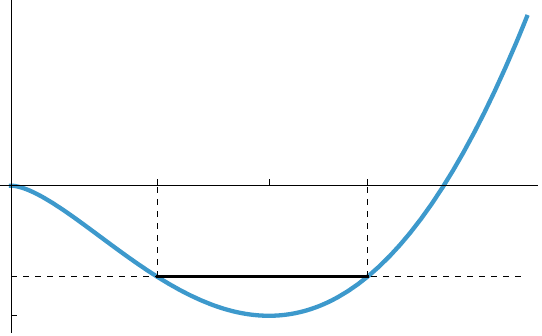}}
  \put(54,58){\footnotesize $x_-$}
  \put(129,58){\footnotesize $x_+$}
  \put(187,58){\footnotesize $x$}
  \put(94,58){\footnotesize $1$}
  \put(-3,58){\footnotesize $0$}
  \put(-3,20){\footnotesize $e$}
  \put(-18,4.5){\footnotesize $W(1)$}
\end{picture}
\caption{Graph of the potential $W$ for $p=15$ ($q=15/14$)
  showing the set $(x_-,x_+)=\{W<e\}$ for $e\in (W(1),0)$.}
\label{fig:W}
\end{figure}

In this section we show that the period $T(E)$ of the oscillator is, up to the factor $\frac2p$, the period function of the potential $W(x)=x^2-q\,x^{2/q}$ on $(0,\infty)$ (Lemma~\ref{lem:formula}). More precisely, $W$ has its minimum at $x=1$ (see Fig.~\ref{fig:W}), and for ${e\in(W(1),0)}$ the level set ${\frac14\dot x^2+W(x)=e}$ is a closed orbit of ${\ddot x=-2W'(x)}$, where the dot denotes the derivative with respect to a new time variable. On each of its two arcs ${\dot x=\pm2\sqrt{e-W(x)}}$, so, as in Step~3 of the proof of Corollary~\ref{cor:osc}, its minimal period is $\T(e)=\int_{\{W<e\}}dx/\sqrt{e-W(x)}$. We then recall the formula for its derivative behind Chicone's criterion (Lemma~\ref{lem:chicone}; see \cite{C}, and also \cites{Sc,CS}), including a proof for completeness, and verify Chicone's convexity condition $N''>0$ for this potential (Lemma~\ref{lem:convex}). This is the core of the proof of Theorem~\ref{prop:03}.

\begin{lemma}\label{lem:formula}
For $c\in(c_0,1)$,
\begin{equation}\label{eq:formula}
\tau(c)=\frac2p\,\T(e),\qquad
\T(e):=\int_{\{W<e\}}\frac{dx}{\sqrt{e-W(x)}},
\end{equation}
where
\[
W(x)=x^2-q\,x^{2/q},\qquad
e=-\frac{1}{p-1}\Big(\frac{q}{2E}\Big)^{p}.
\]
The function $W$ satisfies $W'(x)=2(x-x^{b})$, $b:=1-\frac2p\in(0,1)$, has its unique minimum $W(1)=-\frac1{p-1}$ on $(0,\infty)$, and $W(0)=0$. As $E$ ranges over $(q/2,\infty)$, $e$ increases over $(W(1),0)$. For $e\in(W(1),0)$, the set $\{W<e\}\subset(0,\infty)$ is an interval $(x_-,x_+)$ with $0<x_-<1<x_+$.
\end{lemma}

\begin{proof}
By Corollary~\ref{cor:osc}, $\tau=2\int_{y_-}^{y_+}\frac{dy}{\sqrt{2(E-V(y))}}$. Put $\lambda:=\sqrt{2E/q}$ and substitute $y=\lambda x^{1/p}$. Then $dy=\frac{\lambda}{p}x^{1/p-1}dx$ and
\begin{align*}
2E-y^2-\frac{y^{2-2p}}{p-1}
&= x^{\frac2p-2}\Big(2E\,x^{2-\frac2p}-\lambda^2x^2-\frac{\lambda^{2-2p}}{p-1}\Big)\\
&= \lambda^2x^{\frac2p-2}\big(e-W(x)\big),
\end{align*}
using $2-\frac2p=\frac2q$, $2E=q\lambda^2$, and $e=-\lambda^{-2p}/(p-1)$. Hence ${\frac{dy}{\sqrt{2(E-V)}}=\frac1p\frac{dx}{\sqrt{e-W(x)}}}$, which gives \eqref{eq:formula}. Also, ${W'(x)=2x-2x^{2/q-1}=2(x-x^b)}$, ${W(1)=1-q=-\frac1{p-1}}$, and $E=q/2$ corresponds to $e=-\frac1{p-1}=W(1)$. Since $W$ decreases on $(0,1]$ from $W(0)=0$ to $W(1)$ and increases on $[1,\infty)$ to $+\infty$, $\{W<e\}$ is an interval as stated.
\end{proof}

Consequently, \emph{$\tau$ is strictly increasing in $c$ if and only if $\T$ is strictly increasing on $(W(1),0)$.}

\subsection*{A regularizing substitution}
Put $a:=-W(1)=\frac1{p-1}$, $P:=W-W(1)=W+a$, and $h:=e+a\in(0,a)$. Then $P(1)=P'(1)=0$, $P''(1)=W''(1)=4/p>0$, and $P$ decreases strictly on $(0,1]$ from $P(0^+)=a$ to $0$ and increases strictly on $[1,\infty)$ to $+\infty$. Hence $P(x)=(x-1)^2\rho(x)$ with $\rho$ analytic and positive on $(0,\infty)$, and
\[
\psi(x):=(x-1)\sqrt{\rho(x)}=\operatorname{sgn}(x-1)\sqrt{P(x)}
\]
is analytic with $\psi'>0$ (for $x\neq1$, $\psi'=P'/(2\psi)>0$; and $\psi'(1)=\sqrt{P''(1)/2}$). So $\psi$ is an analytic diffeomorphism of $(0,\infty)$ onto $(-\sqrt a,\infty)$; let $\gamma:=\psi^{-1}$. For $0<h<a$ we have $\{P<h\}=(x_-,x_+)$ with $x_\pm=\gamma(\pm\sqrt h)$, and substituting ${x=\gamma(\sqrt h\sin\alpha)}$ with $|\alpha|<\pi/2$ gives $h-P(x)=h\cos^2\alpha$ and $dx=\gamma'(\sqrt h\sin\alpha)\sqrt h\cos\alpha\,d\alpha$. Thus, for $g$ continuous on $(0,\infty)$,
\begin{equation}\label{eq:subst}
\int_{x_-}^{x_+}g(x)\,(h-P(x))^{\pm\frac12}\,dx=h^{\frac{1\pm1}{2}}\int_{-\pi/2}^{\pi/2}(g\circ\gamma)\,\gamma'\,(\sqrt h\sin\alpha)\,\cos^{1\pm1}\!\alpha\,d\alpha,
\end{equation}
and in particular
\begin{equation}\label{eq:Talpha}
T(h):=\T(h-a)=\int_{-\pi/2}^{\pi/2}\gamma'(\sqrt h\sin\alpha)\,d\alpha .
\end{equation}
Since $\gamma'$ is smooth on $(-\sqrt a,\infty)$ and $\sqrt h\sin\alpha$ stays in the compact set $[-\sqrt h,\sqrt h]$, the integrands in \eqref{eq:subst}--\eqref{eq:Talpha} are smooth in $(h,\alpha)\in(0,a)\times[-\frac\pi2,\frac\pi2]$; in particular $T\in C^\infty(0,a)$.

\begin{lemma}[Chicone's criterion]\label{lem:chicone}
Let $N=P/P'^2$. Then for $0<h<a$,
\[
T'(h)=\frac1h\int_{x_-}^{x_+}N''(x)\sqrt{h-P(x)}\,dx .
\]
\end{lemma}

\begin{proof}
Since $P(1)=P'(1)=0$, $P''(1)=W''(1)=4/p>0$, and $P'\neq0$ on $(0,\infty)\setminus\{1\}$, the functions $P/P'$ and $N$ extend smoothly (indeed analytically) across $x=1$. We have
\[
\frac{d}{dx}\Big[\frac{P}{P'}\sqrt{h-P}\Big]=\Big(\frac{P}{P'}\Big)'\sqrt{h-P}-\frac{P}{2\sqrt{h-P}} .
\]
The function $\frac{P}{P'}\sqrt{h-P}$ is continuous on $[x_-,x_+]$, vanishes at the endpoints, and has integrable derivative. Integrating over $[x_-,x_+]$ and writing $P=h-(h-P)$, we get
\[
hT(h)=\int_{x_-}^{x_+}\mu\sqrt{h-P}\,dx,\qquad \mu=1+2\Big(\frac{P}{P'}\Big)' .
\]
We claim that $F(h):=\int_{x_-}^{x_+}\mu\sqrt{h-P}\,dx$ satisfies $F'(h)=\frac12\int_{x_-}^{x_+}\mu(h-P)^{-1/2}dx$. Indeed, with $k:=(\mu\circ\gamma)\gamma'$, by \eqref{eq:subst} we have
\begin{gather*}
F(h)=h\int_{-\pi/2}^{\pi/2}k(\sqrt h\sin\alpha)\cos^2\alpha\,d\alpha,\\
\frac12\int_{x_-}^{x_+}\frac{\mu\,dx}{\sqrt{h-P}}=\frac12\int_{-\pi/2}^{\pi/2}k(\sqrt h\sin\alpha)\,d\alpha .
\end{gather*}
Differentiating under the integral sign (the integrand is smooth in $(h,\alpha)$),
\[
F'(h)=\int_{-\pi/2}^{\pi/2}k(\sqrt h\sin\alpha)\cos^2\alpha\,d\alpha+\frac12\int_{-\pi/2}^{\pi/2}\big[\sqrt h\cos\alpha\,k'(\sqrt h\sin\alpha)\big]\sin\alpha\cos\alpha\,d\alpha .
\]
The bracket is $\frac{d}{d\alpha}k(\sqrt h\sin\alpha)$, and $\sin\alpha\cos\alpha$ vanishes at $\alpha=\pm\frac\pi2$, so integrating by parts the second term equals
\[
-\frac12\int_{-\pi/2}^{\pi/2}k(\sqrt h\sin\alpha)\,(\cos^2\alpha-\sin^2\alpha)\,d\alpha,
\]
and therefore $F'(h)=\frac12\int_{-\pi/2}^{\pi/2}k(\sqrt h\sin\alpha)\,d\alpha$, as claimed. Hence
\[
T(h)+hT'(h)=\frac12\int_{x_-}^{x_+}\frac{\mu}{\sqrt{h-P}}\,dx,
\qquad\text{i.e.}\qquad
hT'(h)=\frac12\int_{x_-}^{x_+}\frac{\mu-2}{\sqrt{h-P}}\,dx .
\]
Now $\mu-2=2\big(1-\frac{PP''}{P'^2}\big)-1=1-\frac{2PP''}{P'^2}=P'N'$. Since $\frac{P'}{\sqrt{h-P}}=-2\frac{d}{dx}\sqrt{h-P}$, one more integration by parts (the boundary terms $N'\sqrt{h-P}$ vanish at $x_\pm$) gives
\[
\frac12\int_{x_-}^{x_+}\frac{N'P'}{\sqrt{h-P}}\,dx=\int_{x_-}^{x_+}N''\sqrt{h-P}\,dx .\qedhere
\]
\end{proof}

\begin{lemma}\label{lem:convex}
$N''>0$ on $(0,\infty)\setminus\{1\}$.
\end{lemma}

\begin{proof}
Here $P=W-W(1)$ and, with $\omega:=x^{b-1}>0$,
\[
P'=2x(1-\omega),\qquad P''=2(1-b\omega),\qquad P'''=2b(1-b)\,\omega/x .
\]
Differentiating $N=P/P'^2$ twice,
\begin{align*}
N'&=\frac{P'^2-2PP''}{P'^3},\\
N''&=\frac{6PP''^2-2PP'P'''-3P'^2P''}{P'^4}.
\end{align*}

\emph{Step 1: $Q:=3P''^2-P'P'''>0$ on $(0,\infty)$.} We have
\begin{align*}
Q&=4\Big[3(1-b\omega)^2-b(1-b)\,\omega(1-\omega)\Big]\\
&=4\Big[(2b^2+b)\,\omega^2-(7b-b^2)\,\omega+3\Big].
\end{align*}
The quadratic in brackets has positive leading coefficient, and its discriminant
\[
(7b-b^2)^2-12(2b^2+b)=b\,(b-1)^2(b-12)
\]
is negative for $b\in(0,1)$; hence $Q>0$.

\emph{Step 2: the function $G:=\dfrac{P'^4N''}{2Q}=P-\dfrac{3P'^2P''}{2Q}$.} Using $Q'=5P''P'''-P'P''''$, a direct computation gives
\[
G'=\frac{P'^3\,\big(5P'''^2-3P''P''''\big)}{2Q^2};
\]
the terms containing $P''^4$ and $P'P''^2P'''$ cancel. Since $P'''=2b(1-b)x^{b-2}$ and $P''''=-2b(1-b)(2-b)x^{b-3}$,
\[
5P'''^2-3P''P''''=4b(1-b)\,x^{b-3}\Big[3(2-b)-b(1+2b)\,x^{b-1}\Big].
\]

\emph{Step 3: boundary values.} $G(1)=0$ because $P(1)=P'(1)=0$ and $Q(1)=3P''(1)^2>0$. As $x\to0^+$: $P'\sim-2x^b$, $P''\sim-2bx^{b-1}$, $Q\sim4b(2b+1)x^{2b-2}$, so $P'^2P''/Q\sim-2x^{b+1}/(2b+1)\to0$ and
\[
G(0^+)=P(0^+)=W(0)-W(1)=\frac1{p-1}>0 .
\]

\emph{Step 4: signs.} On $(1,\infty)$ we have $P'>0$ and $x^{b-1}<1$, so the bracket exceeds ${3(2-b)-b(1+2b)}={2(1-b)(3+b)>0}$; thus $G'>0$ and $G>G(1)=0$.
On $(0,1)$: $P'<0$, and the bracket is negative for $x<x_1$ and positive for $x>x_1$, where
\[
x_1^{\,b-1}=\frac{3(2-b)}{b(1+2b)}>1,\qquad\text{so } x_1\in(0,1).
\]
Hence $G$ is nondecreasing on $(0,x_1]$ and strictly decreasing on $[x_1,1)$. Therefore $G\ge G(0^+)>0$ on $(0,x_1]$ and $G>G(1)=0$ on $[x_1,1)$.

Thus $G>0$, hence $N''=2QG/P'^4>0$ on $(0,\infty)\setminus\{1\}$.
\end{proof}

\begin{remark}
For $p=2$ one has $b=0$, $W(x)=x^2-2x$, and $N\equiv\frac14$, recovering the isochronicity $\tau\equiv\pi$.
\end{remark}

\section{Proof of \texorpdfstring{Theorem~\ref{prop:03}}{Theorem 2.1}}\label{sec:proofA}

We combine the results of Secs.~\ref{sec:osc} and \ref{sec:chicone} to prove that $\tau$ is strictly increasing, and we compute its limits as $c\to c_0^+$ and $c\to 1^-$.

By Corollary~\ref{cor:osc}, for $c\in(c_0,1)$ the solution is positive and periodic.

\emph{Monotonicity.} By Lemmas~\ref{lem:chicone} and \ref{lem:convex}, $T'(h)>0$ for all $h\in(0,a)$, and $T\in C^\infty(0,a)$. Since $c\mapsto E\mapsto e\mapsto h=e+a$ is a strictly increasing $C^1$ map onto $(0,a)$ (Corollary~\ref{cor:osc} and Lemma~\ref{lem:formula}), the formula $\tau=\frac2p\,T(h)$ shows that $\tau$ is $C^1$ and strictly increasing on $(c_0,1)$.

\emph{The limit $c\to c_0^+$.} Then $h\downarrow0$, and by \eqref{eq:Talpha} and the continuity of $\gamma'$ at $0$,
$T(h)\to\pi\gamma'(0)=\pi/\psi'(1)=\pi/\sqrt{P''(1)/2}$.
Since $P''(1)=W''(1)=2(1-b)=4/p$, this limit is $\pi\sqrt{p/2}$, and
\[
\tau(c_0^+)=\frac2p\,\pi\sqrt{\frac p2}=\frac{2\pi}{\sqrt{2p}} .
\]

\emph{The limit $c\to 1^-$.} Then $h\uparrow a$. For fixed $\alpha\in(-\frac\pi2,\frac\pi2)$ we have $\sqrt h\sin\alpha\to\sqrt a\sin\alpha\in(-\sqrt a,\sqrt a)$, so the integrand in \eqref{eq:Talpha} converges to $\gamma'(\sqrt a\sin\alpha)$. We dominate it uniformly in $h\in(0,a)$. Let $s_2:=-\sqrt a/2$ and $x_2:=\gamma(s_2)\in(0,1)$. On the compact interval $[s_2,\sqrt a]$, $\gamma'\le C$. If $s=\sqrt h\sin\alpha<s_2$, then $x=\gamma(s)\in(0,x_2)$ and
\begin{align*}
\gamma'(s)&=\frac1{\psi'(x)}=\frac{2|\psi(x)|}{|P'(x)|}\le\frac{2\sqrt a}{|P'(x)|},\\
|P'(x)|&=2x^b(1-x^{1-b})\ge2(1-x_2^{1-b})\,x^b .
\end{align*}
Moreover $q\,x^{2/q}\ge q\,x^{2/q}-x^2=-W(x)=a-P(x)=a-h\sin^2\alpha\ge a\cos^2\alpha$, so $x^b\ge(a\cos^2\alpha/q)^{bq/2}$. Hence
\[
0<\gamma'(\sqrt h\sin\alpha)\le C\big(1+|\cos\alpha|^{-bq}\big),\qquad bq=\frac{p-2}{p-1}<1,
\]
which is integrable on $(-\frac\pi2,\frac\pi2)$. By dominated convergence and undoing the substitution (now with $h=a$, $\gamma(-\sqrt a)=0^+$, and $\gamma(\sqrt a)=x_{\max}:=q^{p/2}$, the positive zero of $W$),
\begin{align*}
T(a^-)&=\int_{-\pi/2}^{\pi/2}\gamma'(\sqrt a\sin\alpha)\,d\alpha\\
&=\int_0^{x_{\max}}\frac{dx}{\sqrt{a-P(x)}}=\int_0^{x_{\max}}\frac{dx}{\sqrt{q\,x^{2/q}-x^2}}\\
&=\frac p2\int_0^1\frac{ds}{\sqrt{s(1-s)}}=\frac{\pi p}{2},
\end{align*}
using $x^{2/p}=qs$ in the last step (note $2-\frac2q=\frac2p$). Hence ${\tau(1^-)=\frac2p\cdot\frac{\pi p}{2}=\pi}$.

Strict monotonicity now gives $\frac{2\pi}{\sqrt{2p}}<\tau(c)<\pi$ for all $c\in(c_0,1)$. \qed

\section{Proof of \texorpdfstring{Theorem~\ref{prop:04}}{Theorem A}}\label{sec:proofB}

We deduce Theorem~\ref{prop:04} from Theorem~\ref{prop:03}. Every positive homogeneous solution comes from a solution of \eqref{eq:02}--\eqref{eq:03} whose minimal period divides $2\pi$, and the monotonicity of $\tau$ shows that there is exactly one such solution for each admissible number of periods.

Let $u>0$ on $\R^2\setminus\{0\}$ be a homogeneous weak solution of $\Delta_pu=1$.

\emph{Every solution comes from \eqref{eq:02}.} As shown in Sec.~\ref{sec:phase}, $u=\frac1q\,r^qf(t)^q$, where $f$ is a smooth, positive, $2\pi$-periodic solution of \eqref{eq:02}. Rotating, we may assume $\max f=f(0)$. By Lemma~\ref{lem:admissible}, $c=f(0)\in[c_0,1)$.
\begin{itemize}
\item If $c=c_0$, then $f\equiv c_0$ and $u=\frac1q\,c_0^{\,q}|x|^q$, the radial solution.
\item If $c\in(c_0,1)$, then $2\pi$ must be an integer multiple of the minimal period: $\tau(c)=2\pi/m$, $m\in\N$. By Theorem~\ref{prop:03}, $\frac{2\pi}{\sqrt{2p}}<\frac{2\pi}{m}<\pi$, i.e.\ $2<m<\sqrt{2p}$.
\end{itemize}

\emph{Each admissible $m$ gives exactly one solution.} For each integer $m$ with $3\le m<\sqrt{2p}$, continuity, strict monotonicity, and the limits in Theorem~\ref{prop:03} give exactly one $c_m\in(c_0,1)$ with $\tau(c_m)=2\pi/m$. The function $u=\frac1q\,r^qf_{c_m}^{\,q}$ is $2\pi$-periodic in $t$, positive off the origin, smooth off the origin, and solves $\Delta_pu=1$ classically there. It is also a weak solution in all of $\R^2$. First, $u\in C^1(\R^2)\subset W^{1,p}_{\rm loc}(\R^2)$: indeed $u=O(|x|^q)$ and $|\nabla u|=O(|x|^{q-1})=O(|x|^{1/(p-1)})\to0$ as $x\to0$, so $u$ is differentiable at $0$ with $\nabla u(0)=0$ and $\nabla u$ is continuous there. Next, the field $\mathbf A=|\nabla u|^{p-2}\nabla u$ is continuous with $|\mathbf A|=O(|x|)$ (as $(q-1)(p-1)=1$), so for $\eta\in C_c^\infty(\R^2)$,
\[
\int_{\R^2\setminus B_\varepsilon}\big(\mathbf A\cdot\nabla\eta+\eta\big)\,dx=-\int_{\partial B_\varepsilon}\eta\,\mathbf A\cdot\nu\,dS=O(\varepsilon^2)\to0 .
\]

\emph{Distinctness.} Solutions with different values of $c=\max f$ are not rotations of each other; since $f$ is even, reflections give nothing new; and for a given $c$ the solution is unique by uniqueness for the initial value problem.

\emph{Counting.} If $k^2/2<p\le(k+1)^2/2$, i.e.\ $k<\sqrt{2p}\le k+1$, the integers $m$ with $3\le m<\sqrt{2p}$ are exactly $3,\dots,k$. Together with the radial solution this gives $k-1$ solutions. For $2<p\le9/2$ we have $k=2$, so only the radial solution exists.

\emph{Convexity.} The convexity of $u^{1/q}$ is Proposition~\ref{prop:convex}. \qed

\section{Sign-changing homogeneous solutions}\label{sec:sign}

In this section we prove Theorem~\ref{thm:sign}. We first derive the profile equation for an arbitrary homogeneous solution $u=r^qg(t)$, with no sign assumption (Lemma~\ref{lem:profile}). We then extend the phase variables of Secs.~\ref{sec:phase}--\ref{sec:osc} to the whole punctured phase plane of $z=(qg,g')$ (Lemma~\ref{lem:unified}) and show that trajectories cannot reach $z=0$ unless $\sigma\equiv0$ (Lemma~\ref{lem:noescape}). It follows that a sign-changing profile runs along an orbit of the same oscillator, traversed backwards, with period $2\pi-T(E)\in(\pi,2\pi)$, so it is never $2\pi$-periodic.

The function $\frac1q|x\cdot e|^q$ is indeed a solution: it is $C^1$, and $|\nabla u|^{p-2}\nabla u=(x\cdot e)\,e$ because $(q-1)(p-1)=1$, so its divergence is $1$. Recall from the Introduction that every homogeneous solution has degree $q$.

\subsection*{The profile equation}
Write $u(re^{it})=r^qg(t)$ and put
\[
S:=\sqrt{q^2g^2+g'^2},\qquad A:=q\,S^{p-2}g,\qquad B:=S^{p-2}g' .
\]
Then $\nabla u=r^{q-1}(qg\,e_r+g'\,e_t)$ and, since $(q-1)(p-1)=1$, $|\nabla u|^{p-2}\nabla u=r\,(A\,e_r+B\,e_t)$. For a positive solution, $g=\frac1q f^q$ with $f$ as in Sec.~\ref{sec:phase}. Thus the threshold $c=1$ of Lemma~\ref{lem:admissible} corresponds to $\max g=1/q$.

\begin{lemma}\label{lem:profile}
The profile $g$ is $C^1$ and $2\pi$-periodic, $B\in C^1$, and
\begin{equation}\label{eq:profile}
B'+2q\,S^{p-2}g=1\qquad\text{on }\R .
\end{equation}
On the open set $\{S\neq0\}$, $g$ is smooth and $z:=(qg,g')$ solves a smooth autonomous system on $\R^2\setminus\{0\}$. If $S(t^*)=0$, then $g>0$ on a punctured neighbourhood of $t^*$; in particular the zeros of $S$ are isolated.
\end{lemma}

\begin{proof}
By homogeneity, $g\in W^{1,p}(\R/2\pi\mathbb Z)$; in particular $g$ is continuous. Test the equation with $\eta=\beta(r)\xi(t)$, where $\beta\in C_c^\infty(0,\infty)$ and $\xi$ is smooth and $2\pi$-periodic. Since $\nabla\eta=\beta'\xi\,e_r+r^{-1}\beta\xi'\,e_t$ and $\int_0^\infty r^2\beta'\,dr=-2\int_0^\infty r\beta\,dr$,
\[
0=\int_{\R^2}\big(|\nabla u|^{p-2}\nabla u\cdot\nabla\eta+\eta\big)\,dx=\int_0^\infty r\beta\,dr\int_0^{2\pi}\big(-2A\xi+B\xi'+\xi\big)\,dt .
\]
Choosing $\beta$ with $\int_0^\infty r\beta\,dr\neq0$ gives $B'=1-2A$ in $\mathcal D'$. Since $A\in L^1$, $B$ is continuous. Let $\Lambda(g,v):=(q^2g^2+v^2)^{\frac{p-2}2}v$, so that $B=\Lambda(g,g')$. For fixed $g$, $v\mapsto\Lambda(g,v)$ is a strictly increasing bijection of $\R$, so $\Lambda(g,v)=B$ defines $v=H(g,B)$ for a function $H$ on $\R^2$. Since $|\Lambda(g,v)|\ge|v|^{p-1}$, $H$ is locally bounded, and its graph is closed; hence $H$ is continuous. Thus $g'=H(g,B)$ a.e., with a continuous right-hand side, so $g\in C^1$. Then $A$ is continuous, $B\in C^1$, and \eqref{eq:profile} holds classically.

On $\R^2\setminus\{0\}$ we have $\partial_v\Lambda=S^{p-4}\big(S^2+(p-2)v^2\big)>0$, with $S=\sqrt{q^2g^2+v^2}$, so $H$ is smooth on $\R^2\setminus\{0\}$ by the implicit function theorem. Since $\{S\neq0\}=\{(g,B)\neq0\}$ and $g,B\in C^1$, the function $g'=H(g,B)$ is $C^1$ on $\{S\neq0\}$, i.e.\ $g\in C^2$ there. Differentiating $B=\Lambda(g,g')$, \eqref{eq:profile} can now be solved for $g''$ as a smooth function of $(g,g')\in\R^2\setminus\{0\}$, and $g$ is smooth on $\{S\neq0\}$ by bootstrap.

If $S(t^*)=0$, then $B(t^*)=0$ and, by \eqref{eq:profile} and $|A|\le S^{p-1}$, $B'(t^*)=1$. So $B$, and with it $g'$, has the sign of $t-t^*$ near $t^*$. Hence $g$ has a strict local minimum $g(t^*)=0$ at $t^*$.
\end{proof}

\subsection*{Unified phase variables}
On $\{S\neq0\}$ write $qg=S\cos\varphi$, $g'=S\sin\varphi$, with $\varphi$ a continuous argument on each interval, and set
\begin{gather*}
\theta:=t+\varphi,\qquad w:=\cos^2\varphi+(p-1)\sin^2\varphi,\\
X:=\frac{qg}{S^p},\qquad U:=\frac{g'}{S^p},\qquad \sigma:=X-1 .
\end{gather*}
As in Sec.~\ref{sec:phase}, $\theta$ is the polar angle of $\nabla u$. The map $z=(qg,g')\mapsto(X,U)=z/|z|^p$ is the inversion $(S,\varphi)\mapsto(S^{1-p},\varphi)$, a diffeomorphism of $\R^2\setminus\{0\}$ onto itself.

Where $g>0$, let $f=(qg)^{1/q}$ and $R^2=f^2+f'^2$. Since $g'=f^{q-1}f'$, we have $S=f^{q-1}R$, hence $X=R^{-p}$ and $U=(1+\sigma)\zeta$ with $\zeta=f'/f$. So $\sigma$, $\varphi$, and $w$ agree with Sec.~\ref{sec:phase}, and $\operatorname{sgn}\sigma=\operatorname{sgn}(1-R)$. Moreover,
\[
g=0\iff X=0\iff\sigma=-1 .
\]
The new variables are smooth across zeros of $g$ at which $S\neq0$.

\begin{lemma}\label{lem:unified}
On $\{S\neq0\}$ we have
\[
\theta'=\frac\sigma w,\qquad \sigma'=-p\,\frac{\sigma U}{w},\qquad U'=\frac{\sigma^2-1-(p-1)U^2}{w} .
\]
Where moreover $\sigma\neq0$, put $\epsilon=\operatorname{sgn}\sigma$, $y:=|\sigma|^{1/p}$, and $Y:=-\epsilon|\sigma|^{\frac1p-1}U$. Then
\[
y'=\theta'\,Y,\qquad Y'=\theta'\,(y^{1-2p}-y),
\]
and
\[
E:=\tfrac12Y^2+V(y)=\tfrac12|\sigma|^{-2/q}\Big(U^2+\sigma^2+\frac1{p-1}\Big)
\]
is constant. For $\epsilon=+1$ this is Proposition~\ref{prop:osc}.
\end{lemma}

\begin{proof}
Let $M=S^{p-1}$ and $L=S'/S$, so that $M'/M=(p-1)L$. Since $B=M\sin\varphi$ and $S^{p-2}g=M\cos\varphi/q$, equation \eqref{eq:profile} and the identity $(qg)'=q\,g'$ read
\[
(M\sin\varphi)'=1-2M\cos\varphi,\qquad (S\cos\varphi)'=q\,S\sin\varphi .
\]
This is the linear system
\[
L\cos\varphi-\varphi'\sin\varphi=q\sin\varphi,\qquad (p-1)L\sin\varphi+\varphi'\cos\varphi=M^{-1}-2\cos\varphi,
\]
with determinant $w$. Using $(p-1)q=p$ and $(p-1)(q-2)=2-p$, its solution is
\begin{align*}
\varphi'&=\frac{M^{-1}\cos\varphi-2\cos^2\varphi-p\sin^2\varphi}{w},\\
L&=\frac{\sin\varphi\,\big(M^{-1}+(q-2)\cos\varphi\big)}{w}.
\end{align*}
Since $X=M^{-1}\cos\varphi$, this gives $\theta'=1+\varphi'=(X-1)/w=\sigma/w$. Next, $U=M^{-1}\sin\varphi$. Differentiating, we get
\begin{align*}
X'&=-M^{-1}\big(\varphi'\sin\varphi+(p-1)L\cos\varphi\big)\\
&=-\frac{p\,(X-1)\,M^{-1}\sin\varphi}{w}=-p\,\frac{\sigma U}{w},\\
U'&=M^{-1}\big(\varphi'\cos\varphi-(p-1)L\sin\varphi\big)\\
&=\frac{X^2-(p-1)U^2-2X}{w}=\frac{\sigma^2-1-(p-1)U^2}{w}.
\end{align*}
Where $\sigma\neq0$, divide by $\theta'=\sigma/w$. This gives $d\sigma/d\theta=-pU$ and $dU/d\theta=(\sigma^2-1-(p-1)U^2)/\sigma$. Then $dy/d\theta=\frac\epsilon p|\sigma|^{\frac1p-1}\frac{d\sigma}{d\theta}=Y$. Using $1/\sigma=\epsilon/|\sigma|$,
\begin{align*}
\frac{dY}{d\theta}&=-|\sigma|^{\frac1p-2}\Big[(p-1)U^2+\sigma^2-1-(p-1)U^2\Big]\\
&=|\sigma|^{\frac1p-2}(1-\sigma^2)=y^{1-2p}-y .
\end{align*}
Thus $\frac{d}{d\theta}(y,Y)=(Y,-V'(y))$, so $E$ is constant, and the formula for $E$ follows by substitution.
\end{proof}

Let $\Phi(z):=(y,Y)$, and let
\[
D_+:=\{z\neq0:\ X>1\},\qquad D_-:=\{z\neq0:\ X<1\},
\]
so that $D_\epsilon=\{z\neq0:\ \operatorname{sgn}\sigma=\epsilon\}$ for $\epsilon=\pm1$. Composing the inversion with $(X,U)\mapsto\big(|X-1|^{1/p},\,\mp|X-1|^{\frac1p-1}U\big)$, we see that $\Phi$ maps $D_+$ diffeomorphically onto $(0,\infty)\times\R$. It maps $D_-$ diffeomorphically onto $\big((0,\infty)\times\R\big)\setminus\{(1,0)\}$; the missing point corresponds to $X=U=0$, i.e.\ $S=\infty$. On $D_+$ we have $g>0$ and $R<1$; this is the region of Sec.~\ref{sec:osc}. The region $D_-$ contains $\{g\le0\}\setminus\{0\}$.

\begin{figure}
  \begin{picture}(195,195)
    \put(0,0){\includegraphics[scale=.75]{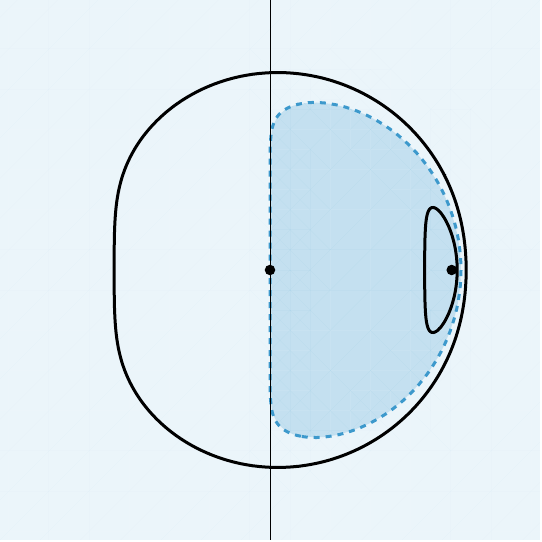}}
    \put(90,90){\footnotesize $0$}
    \put(110,110){\footnotesize $D_+$}
    \put(170,170){\footnotesize $D_-$}
    \put(110,70){\footnotesize $\Phi^{-1}(\Gamma_E)$}
    \put(75,10){\footnotesize $g=0$}
    \put(125,80){\line(2,1){26}}
    \put(125,68){\line(1,-2){13.5}}
    \put(149,149){\scalebox{1.5}{\vector(1,-1){0}}}
    \put(153.5,105){\scalebox{1.5}{\vector(0,1){0}}}
     \put(170,97){\footnotesize $(c_0^q,0)$}
  \end{picture}
  \caption{Regions $D_+$ and $D_-$, each containing one of the two components of $\Phi^{-1}(\Gamma_E)$ for $E>q/2$, shown for $p=15$. A solution curve $z(t)=(q g(t),g'(t))$ with $\sigma\not\equiv0$ traverses one such component and stays entirely inside $D_+$ or $D_-$.}
  \label{fig:DpDmD0OKC}
\end{figure}

\begin{lemma}[No escape]\label{lem:noescape}
Let $J$ be a connected component of $\{t:S(t)\neq0\}$, and suppose $\sigma\neq0$ at some point of $J$. Then $J=\R$, $\sigma$ has a constant sign $\epsilon$ on $\R$, $E$ is constant, and $z(\R)\subset K:=\Phi^{-1}(\Gamma_E)\cap D_\epsilon$, where $\Gamma_E=\{\frac12Y^2+V(y)=E\}$. The set $K$ is a compact subset of $D_\epsilon$. If $\epsilon=-1$, then $E>q/2$.
\end{lemma}

\begin{proof}
On $J$, $\sigma'=\sigma\cdot(-pU/w)$, so $\sigma$ has a constant sign $\epsilon$. Hence $z(J)\subset D_\epsilon$, and by Lemma~\ref{lem:unified} $E$ is constant on $J$.

By Step~3 of Corollary~\ref{cor:osc}, $\Gamma_E$ is compact. It equals $\{(1,0)\}$ if $E=q/2$, and otherwise it is a closed curve around $(1,0)$ not containing that point. If $\epsilon=-1$, then $(1,0)\notin\Phi(D_-)$, so $E>q/2$. In both cases $\Gamma_E\subset\Phi(D_\epsilon)$. Since $\Phi|_{D_\epsilon}$ is a diffeomorphism onto $\Phi(D_\epsilon)$, $K=(\Phi|_{D_\epsilon})^{-1}(\Gamma_E)$ is compact and $K\subset D_\epsilon\subset\R^2\setminus\{0\}$. (See Fig.~\ref{fig:DpDmD0OKC} for an illustration.)

If $J$ had a finite endpoint $t^*$, then $z(t^*)=0$ by maximality of $J$. But $z(t^*)$ is a limit of points of $K$, so $z(t^*)\in K$, a contradiction.
\end{proof}

\begin{proof}[Proof of Theorem~\ref{thm:sign}]
The set $\{S\neq0\}$ is nonempty, since $g\equiv0$ contradicts \eqref{eq:profile}.

\emph{Case A: $\sigma\equiv0$ on $\{S\neq0\}$.} On each component $J$ of $\{S\neq0\}$ we have $X=1$. Hence $g>0$ and $R\equiv1$, and by \eqref{eq:key}, $f''+f=0$. So $f=\cos(t-t_J)$ on $J$, and $S=f^{q-1}$ is positive on $(t_J-\frac\pi2,t_J+\frac\pi2)$ and vanishes at its endpoints. Thus $J$ is exactly this interval, of length $\pi$.

By Lemma~\ref{lem:profile}, the complement of $\{S\neq0\}$ consists of isolated points. Therefore $\R/2\pi\mathbb Z$ is the union of two such arcs and their two common endpoints, and $g(t)=\frac1q|\cos(t-t_0)|^q$. This means $u=\frac1q|x\cdot e|^q$ with $e=(\cos t_0,\sin t_0)$.

\emph{Case B: $\sigma(t_0)\neq0$ for some $t_0$ with $S(t_0)\neq0$.} By Lemma~\ref{lem:noescape}, $S\neq0$ everywhere and $\sigma$ has a constant sign. If $\sigma>0$, then $X>1$, so $g>0$ everywhere, and we are in the setting of Theorem~\ref{prop:04}. It remains to exclude $\sigma<0$.

So let $\sigma<0$ on $\R$, and let $K\subset D_-$ and $E>q/2$ be as in Lemma~\ref{lem:noescape}. Let $\varphi$ be a continuous argument of $z$ on $\R$ and $\theta=t+\varphi$. Then
\[
\theta'=\sigma/w\le-\min_K|\sigma|/(p-1)<0,
\]
so $\theta$ is a decreasing bijection of $\R$. By Lemma~\ref{lem:unified}, $Z:=\Phi\circ z$ satisfies $Z'=\theta'(t)\,\mathbf F(Z)$, where $\mathbf F(y,Y)=(Y,y^{1-2p}-y)$ is the oscillator field. Hence $Z(t)=\mathbf Y(\theta(t))$, where $\mathbf Y$ is the solution of $\ddot y+y=y^{1-2p}$ with $\mathbf Y(\theta(0))=Z(0)$, as in Step~2 of Corollary~\ref{cor:osc}. The solution $\mathbf Y$ runs along $\Gamma_E$ with minimal period $T(E)$, and $\Phi|_{D_-}$ is injective, while $z(\R)\subset D_-$. Therefore
\[
z(t)=z(0)\iff\theta(0)-\theta(t)\in T(E)\,\mathbb Z .
\]
So the minimal period $\tau$ of $z$, which is the minimal period of $g$, satisfies $\theta(0)-\theta(\tau)=T(E)$.

\emph{Winding.} We have $g=0\iff\sigma=-1\iff y=1$. The curve $\Gamma_E$ meets $\{y=1\}$ in exactly two points, $Y=\pm\sqrt{2E-q}$, and $Z$ traverses $\Gamma_E$ exactly once per period. So $g$ has exactly two zeros per period, both with $g'\neq0$; in particular $g$ changes sign. At a zero, $\cos\varphi=0$, $w=p-1$, and $\sigma=-1$, so
\[
\varphi'=\theta'-1=-\frac p{p-1}<0 .
\]
Thus $\varphi$ crosses the odd multiples of $\frac\pi2$ only downwards, and between consecutive zeros it stays in an interval $\big((2k-1)\frac\pi2,(2k+1)\frac\pi2\big)$. Pick $t_1$ with $g(t_1)\neq0$. Over one period, $\varphi$ moves down by exactly two such intervals, and $\varphi(t_1+\tau)\equiv\varphi(t_1)\pmod{2\pi}$. Hence $\varphi(t_1+\tau)-\varphi(t_1)=-2\pi$: the vector $(qg,g')$ winds once clockwise. Since $\theta'=\sigma/w$ is a function of $z$, it is $\tau$-periodic, so $\theta(t_1+\tau)-\theta(t_1)=\theta(\tau)-\theta(0)$. Consequently
\[
-T(E)=\theta(t_1+\tau)-\theta(t_1)=\tau-2\pi,\qquad\text{i.e.}\qquad \tau=2\pi-T(E).
\]

\emph{Conclusion.} By Corollary~\ref{cor:osc}, every $E>q/2$ is the energy of the positive solution with some $c\in(c_0,1)$, whose minimal period is $T(E)$. By Theorem~\ref{prop:03}, $\frac{2\pi}{\sqrt{2p}}<T(E)<\pi$, and therefore
\[
\pi<\tau<2\pi\Big(1-\frac1{\sqrt{2p}}\Big)<2\pi .
\]
Since $g$ is $2\pi$-periodic, $2\pi=m\tau$ for some $m\in\N$, which is impossible for $\tau\in(\pi,2\pi)$.
\end{proof}

\begin{remark}
(i) The argument of Case~B also describes the ODE solutions themselves. For every $c>1$, the solution of \eqref{eq:profile} with $g(0)=c^q/q$, $g'(0)=0$ has $S(0)\neq0$ and $\sigma(0)=c^{-p}-1<0$. On its maximal interval of existence in $\R^2\setminus\{0\}$, $\sigma$ keeps its sign (as $\sigma'=-p\sigma U/w$) and $E$ is conserved, so $z$ stays in the compact set $K=(\Phi|_{D_-})^{-1}(\Gamma_E)\subset D_-$, as in Lemma~\ref{lem:noescape}; hence the solution is global. By the proof above, it is periodic and sign-changing, with exactly two simple zeros per period and minimal period
\[
\tau(c)=2\pi-T(E),\qquad E=V\big((1-c^{-p})^{1/p}\big).
\]
Thus every closed orbit of $\ddot y+y=y^{1-2p}$ carries two solutions: a positive one, traversed forwards in $D_+$ with $\tau=T(E)$, and a sign-changing one, traversed backwards in $D_-$ with $\tau=2\pi-T(E)$. By Theorem~\ref{prop:03}, $\tau(c)$ increases from $\pi$ (as $c\to1^+$) to $2\pi(1-1/\sqrt{2p})$ (as $c\to\infty$). The latter value is the angular period of the $q$-homogeneous $p$-harmonic functions in the plane, by the explicit formulas of \cites{Kr,Ar}, and these functions are the limits of our solutions as $c\to\infty$. Indeed, let $u=r^qg$ be the corresponding solution of $\Delta_pu=1$ (in a sector, or on the universal cover of $\R^2\setminus\{0\}$). Since $\Delta_p$ is homogeneous of degree $p-1$ and $q(p-1)=p$, the function $v_c:=qc^{-q}u$ solves
\[
\Delta_pv_c=\varepsilon:=q^{p-1}c^{-p}\to0,\qquad v_c(1,0)=1,\quad \nabla v_c(1,0)=q\,e_1 .
\]
Its profile $h_c=qc^{-q}g$ satisfies $h_c(0)=1$, $h_c'(0)=0$, and $B'+2A=\varepsilon$, with $S$, $A$, and $B$ now formed from $h_c$. In the proof of Lemma~\ref{lem:unified} this replaces $M^{-1}$ by $\varepsilon M^{-1}$:
\begin{align*}
\varphi'&=\frac{\varepsilon S^{1-p}\cos\varphi-2\cos^2\varphi-p\sin^2\varphi}{w},\\
(\log S)'&=\frac{\sin\varphi\,\big(\varepsilon S^{1-p}+(q-2)\cos\varphi\big)}{w},
\end{align*}
a system that is smooth in $(\log S,\varphi,\varepsilon)\in\R^3$, with initial value $(S,\varphi)(0)=(q,0)$. For $\varepsilon=0$ the right-hand side is bounded and independent of $S$, so the solution is global and defines a profile $h_\infty$ with $\Delta_p(r^qh_\infty)=0$ and $\nabla(r^qh_\infty)\neq0$. By continuous dependence on parameters, $h_c\to h_\infty$ in $C^1_{\rm loc}(\R)$. For $\varepsilon=0$ we also have $\varphi'\le-\frac p{p-1}$, and $d\log S/d\varphi=-(q-2)\sin\varphi\cos\varphi/(2\cos^2\varphi+p\sin^2\varphi)$ is odd and $\pi$-periodic, while $dt/d\varphi=-w/(2\cos^2\varphi+p\sin^2\varphi)$ is even and $\pi$-periodic. Hence, whenever $\varphi$ decreases by $\pi$, $S$ returns to its value and the elapsed time is the same constant $\frac12\tau_\infty$, i.e.\ $h_\infty(t+\frac12\tau_\infty)=-h_\infty(t)$, where
\begin{align*}
\frac{\tau_\infty}2&=\int_0^\pi\frac{\cos^2\varphi+(p-1)\sin^2\varphi}{2\cos^2\varphi+p\sin^2\varphi}\,d\varphi\\
&=\pi-\int_0^\pi\frac{d\varphi}{2\cos^2\varphi+p\sin^2\varphi}=\pi\Big(1-\frac1{\sqrt{2p}}\Big).
\end{align*}
Since $\varphi$ decreases strictly, by $2\pi$ over $[0,\tau_\infty]$, the minimal period of $h_\infty$ is $\tau_\infty$, and it equals $\lim_{c\to\infty}\tau(c)$.

(ii) This also explains why positive solutions with $c<1$ never vanish: they live in $D_+=\{X>1\}$, where $g>0$. They cannot cross the invariant line $\{X=1\}=\{R=1\}$, and by Lemma~\ref{lem:noescape} they cannot reach $z=0$.

(iii) The assumption $p>2$ is essential. For $p=2$, $T\equiv\pi$ gives $\tau=\pi$, and indeed $u=\frac14|x|^2+a(x_1^2-x_2^2)$ with $|a|>\frac14$ is a sign-changing homogeneous solution of $\Delta u=1$. For $|a|=\frac14$ one obtains $\frac12(x\cdot e)^2$, the case $p=2$ of the one-dimensional solution in Theorem~\ref{thm:sign}.
\end{remark}

\section{Proof of \texorpdfstring{Theorem~\ref{thm:obst}}{Theorem C}}\label{sec:obst}

We prove Theorem~\ref{thm:obst} by applying the analysis of Sec.~\ref{sec:sign} to the profile of a global solution of the obstacle problem. If the coincidence set is the origin, Theorem~\ref{prop:04} applies. Otherwise, on each component of the positivity set the profile must be the one-dimensional one, which forces the positivity set to be a half-plane or the complement of a line.

Let $u\not\equiv0$ be a homogeneous global solution of the $p$-obstacle problem in $\R^2$. As noted before Theorem~\ref{thm:obst}, $u$ has degree $q$, so $u(re^{it})=r^qg(t)$ with $g\ge0$ and $g\in W^{1,p}(\R/2\pi\mathbb Z)$. We use the notation $S$, $A$, $B$, $z=(qg,g')$, and $\sigma$ of Sec.~\ref{sec:sign}.

\emph{Step 1: the profile equation.} The computation in the proof of Lemma~\ref{lem:profile}, with the zero-order term $\eta$ replaced by $\chi_{\{u>0\}}\eta=\chi_{\{g>0\}}(t)\,\beta(r)\xi(t)$, gives
\[
B'+2q\,S^{p-2}g=\chi_{\{g>0\}}\qquad\text{in }\mathcal D'(\R).
\]
As there, $B$ is continuous and $g\in C^1$. On the open set $\{g>0\}$ the right-hand side equals $1$, so \eqref{eq:profile} holds there. Since $S>0$ on $\{g>0\}$, $g$ is smooth there and Lemma~\ref{lem:unified} applies. If $g(t^*)=0$, then $t^*$ is a minimum point of the $C^1$ function $g\ge0$, so $g'(t^*)=0$, i.e.\ $z(t^*)=0$.

\emph{Step 2: trivial coincidence set.} If $g>0$ on $\R$, then $\chi_{\{u>0\}}=1$ a.e., so $u$ is a positive homogeneous weak solution of $\Delta_pu=1$ in $\R^2$. By Theorem~\ref{prop:04}, $u$ is one of the solutions in (c).

\emph{Step 3: components of the positivity set.} Suppose now that $g$ vanishes somewhere. Since $u\not\equiv0$, the open set $\{g>0\}\subset\R$ is nonempty, and each of its components is a bounded interval $J$ with $g=0$ at both endpoints. By Step~1, $S>0$ on $J$ and $z=0$ at the endpoints, so $J$ is a component of $\{S\neq0\}$. The proof of Lemma~\ref{lem:noescape} uses only Lemma~\ref{lem:unified} on $J$ and the vanishing of $z$ at finite endpoints of $J$. It therefore applies verbatim: if $\sigma\neq0$ somewhere on $J$, then $J=\R$, a contradiction. Hence $\sigma\equiv0$ on $J$. As in Case~A of the proof of Theorem~\ref{thm:sign}, $g=\frac1q\cos^q(t-t_J)$ on $J$ and $J=(t_J-\frac\pi2,t_J+\frac\pi2)$, an interval of length $\pi$.

\emph{Step 4: conclusion.} The components of $\{g>0\}$ project to pairwise disjoint open arcs of length $\pi$ in $\R/2\pi\mathbb Z$, so there are one or two of them. If there is one, then $g(t)=\frac1q\big(\cos(t-t_0)\big)_+^q$, i.e.\ $u=\frac1q(x\cdot e)_+^q$ with $e=(\cos t_0,\sin t_0)$. If there are two, they are complementary half-circles, $g(t)=\frac1q|\cos(t-t_0)|^q$, and $u=\frac1q|x\cdot e|^q$.

\emph{Converse.} For $u=\frac1q(x\cdot e)_+^q$ we have $|\nabla u|^{p-2}\nabla u=(x\cdot e)_+\,e$, since $(q-1)(p-1)=1$. This is a Lipschitz field with divergence $\chi_{\{x\cdot e>0\}}=\chi_{\{u>0\}}$. The functions in (b) and (c) are nonnegative weak solutions of $\Delta_pu=1$ (Theorems~\ref{prop:04} and \ref{thm:sign}) whose zero sets are null, so $\chi_{\{u>0\}}=1$ a.e.\ and \eqref{eq:obst} holds.
\qed

\begin{remark}
The argument does not use the $C^{1,\alpha}$ regularity of solutions of the obstacle problem: $C^1$ regularity of the profile follows from the equation, as in Lemma~\ref{lem:profile}. Steps~3 and 4 do not use $p>2$. For $p=2$ they recover the classical fact that a nontrivial homogeneous global solution with $\{u=0\}\neq\{0\}$ is $\frac12(x\cdot e)_+^2$ or $\frac12(x\cdot e)^2$. The difference between $p=2$ and $p>2$ lies entirely in Step~2, i.e.\ in Theorem~\ref{prop:04}.
\end{remark}

\section*{AI disclosure}
The problem formulation, the reduction to the profile ODE, and the statements of all main results---in particular Theorem~\ref{prop:03} (including the limiting periods $2\pi/\sqrt{2p}$ and $\pi$) and Theorems~\ref{prop:04}--\ref{thm:obst}---are due to the author. In preparing the manuscript, the author made substantial use of Antigravity, an agentic AI assistant (Google DeepMind) running Claude Opus~5.5 (Anthropic), which found the transformation to the conservative oscillator $\ddot y+y=y^{1-2p}$, carried out the verification of Chicone's criterion and the phase-plane completion of Theorems~\ref{thm:sign} and \ref{thm:obst}, and assisted in drafting the text and compiling the bibliography. Additional proof-checking passes were performed using Gemini~4 Neon and Gemini~4 Carbon (Google DeepMind). The author personally verified all proofs, calculations, and references in detail, shaped the final exposition, and takes full responsibility for the content of the paper.

\end{document}